\documentclass[11pt]{amsart}
\usepackage{tikz}
\usepackage[T1]{fontenc}
\usepackage{lmodern}
\usepackage[expansion=false]{microtype}
\usepackage{amsmath,amssymb,graphicx}
\usepackage[hidelinks,bookmarks=false]{hyperref}
\hypersetup{pdftitle={Self-similar sets of positive Lebesgue measure and empty interior},
            pdfauthor={Kan Jiang and Lifeng Xi}}
\calclayout
\newtheoremstyle{paper}{.8\baselineskip}{.8\baselineskip}{\itshape}{}
  {\normalfont\scshape}{.}{.55em}{}
\theoremstyle{paper}
\newtheorem{theorem}{Theorem}[section]
\newtheorem{lemma}[theorem]{Lemma}
\numberwithin{equation}{section}

\definecolor{inkblue}{rgb}{.06,.27,.39}
\definecolor{markred}{rgb}{.69,.245,.095}

\newcommand{\R}{\mathbb R}
\newcommand{\N}{\mathbb N}
\newcommand{\Z}{\mathbb Z}
\newcommand{\B}{\mathcal B}
\newcommand{\Leb}{\mathcal L}
\newcommand{\PP}{\mathbb P}
\newcommand{\E}{\mathbb E}
\newcommand{\intr}{\operatorname{int}}
\newcommand{\Lip}{\operatorname{Lip}}
\newcommand{\om}{\omega}
\newcommand{\disti}[1]{\lVert#1\rVert_\infty}

\ifdefined\pdfxform
\newsavebox{\hullbox}
\newcommand{\hullframe}[1]{%
  \setbox\hullbox=\hbox to 241.42136bp{\vrule width0pt height100bp#1\hss}%
  \pdfxform\hullbox\edef\hullid{\the\pdflastxform}}
\newcommand{\branch}[3]{%
  \rlap{\kern#2bp\raise#3bp\hbox{\scalebox{#1}{\pdfrefxform\hullid}}}}
\newcommand{\iteratehull}{%
  \hullframe{\branch{.70710678}{0}{0}%
    \branch{.70710678}{70.710678}{0}%
    \branch{.29289322}{0}{70.710678}%
    \branch{.29289322}{29.289322}{70.710678}}}
\newcommand{\showsets}{%
  \hullframe{\pdfliteral{q 0.06 0.27 0.39 rg 0 0 m 241.42136 0 l
                 41.42136 100 l 0 100 l h f Q}}%
  \iteratehull\iteratehull\pdfrefxform\hullid\hfill
  \iteratehull\iteratehull\iteratehull\iteratehull\iteratehull\iteratehull
  \pdfrefxform\hullid}

\fi

\begin{document}
\title[Self-similar sets of positive measure and empty interior]
{Self-similar sets of positive Lebesgue measure\\ and empty interior}
\author{Kan Jiang}
\address[K. Jiang]{Department of Mathematics, Ningbo University,\newline Ningbo 315211, People's Republic of China}
\email{jiangkan@nbu.edu.cn}
\author{Lifeng Xi}
\address[L. Xi]{Department of Mathematics, Ningbo University,\newline Ningbo 315211, People's Republic of China}
\email{xilifeng@nbu.edu.cn}
\date{}
\begin{abstract}
We answer two questions of Pollicott on self-similar sets of positive
Lebesgue measure and empty interior. On the line we take the maps
$x\mapsto(x+j)/D$ with $D\in\{4^s,3^s\}$ and $1\leq j\leq D-2$.
For every odd integer $s\geq65$ the attractor has empty interior and
length greater than $1-2^{44}/3^s$. In the plane we give a family of
examples generated by four similarities. Almost every horizontal
section at a height in $[0,1]$ contains an interval, although the
heights at which the section has length zero are dense in $[0,1]$.
Both proofs are elementary.
\end{abstract}
\maketitle

\section{Introduction}

Peres and Solomyak~\cite[Question~2.4]{PS} asked whether a self-similar
set of positive Lebesgue measure can have empty interior.
Cs\"ornyei, Jordan, Pollicott, Preiss and Solomyak~\cite{CJ} answered
this question in the plane. They constructed two families of systems
with ten and six similarities, respectively, for which almost every
choice of the parameters gives such a set.
Pollicott~\cite[Questions~24.1 and 24.2, p.~315]{H} asked whether one
can use fewer similarities in the plane and whether there is an
example on the real line.

Baker and Sidorov~\cite{BS} gave an explicit planar example generated
by countably many similarities. Almost every horizontal section of
their set contains an interval. On the line, Baker, Banaji, Feng, Lai and
Xiong~\cite[Theorem~1.7]{BB} obtained positive measure and empty
interior for the attractor of two bi-Lipschitz contractions. For a
random version of the problem see Dekking, Simon, Sz\'ekely and
Szekeres~\cite{D}.

In this paper we answer both questions of Pollicott in the affirmative.
We write $\Leb^d$ for Lebesgue measure on $\R^d$, $\N=\{1,2,\ldots\}$
and $\N_0=\N\cup\{0\}$. The attractor of a finite family $\mathcal F$
of contracting similarities is the unique nonempty compact set $K$
satisfying $K=\bigcup_{f\in\mathcal F}f(K)$.

For an integer $D\geq3$ let
\[
 \mathcal F_D=\{f_{D,j}:1\leq j\leq D-2,\ j\in\Z\},
 \qquad f_{D,j}(x)=\frac{x+j}{D}.
\]
The attractor of $\mathcal F_D$ consists of the numbers in $[0,1]$
admitting a base-$D$ expansion which omits $0$ and $D-1$. It has
length zero. The union of two such families can generate a set of
length arbitrarily close to one.

\begin{theorem}\label{thm:line}
Let $s\geq65$ be an odd integer, $M=4^s$ and $N=3^s$. The attractor
$K_s$ of $\mathcal F_M\cup\mathcal F_N$ satisfies
\[
 \Leb^1(K_s)>1-\frac{2^{44}}{3^s}
 \qquad\text{and}\qquad \intr K_s=\varnothing.
\]
In fact, $k/M^h\notin K_s$ for every odd integer $k$ and every $h\in\N$.
\end{theorem}

For a sequence $\mathbf D=(D_n)_{n\geq1}\in\{M,N\}^{\N}$ let
\begin{equation}\label{expansion}
 K(\mathbf D)=
 \left\{\sum_{n=1}^{\infty}\frac{d_n}{D_1\cdots D_n}\
 \bigg|\ d_n\in\{1,\ldots,D_n-2\}\right\}.
\end{equation}
Composing the similarities gives $K_s=\bigcup_{\mathbf D}K(\mathbf D)$.
For each fixed $\mathbf D$, the level $n$ intervals have total length
\[
 \prod_{j=1}^n(1-2/D_j)\leq(1-2/M)^n\longrightarrow0.
\]
Thus no countable family of sequences of bases accounts for a set
of positive length. Once the bases may depend on $x$, we can even
prescribe their frequencies. We shall find a single measurable
set $G\subset K_s$ with $\Leb^1(G)>1-2^{44}/3^s$ such that, for every
$x\in G$ and every $\alpha\in[1/3,2/3]$, there is a sequence $\mathbf D$
with $x\in K(\mathbf D)$ and
\[
 \lim_{n\to\infty}\frac{\#\{1\leq j\leq n:D_j=M\}}{n}=\alpha.
\]

In the plane let $m\geq2$ be an integer and let $a=2^{-1/m}$,
$b=1-a$. Denote by $E_m$ the attractor of the four similarities
\begin{equation}\label{four}
 \begin{aligned}
 F_{0,j}(x,y)&=(a(x+j),ay),\\
 F_{1,j}(x,y)&=(b(x+j),a+by),
 \end{aligned}
 \qquad j=0,1.
\end{equation}
Write $E_m(y)=\{x:(x,y)\in E_m\}$.

\begin{theorem}\label{thm:plane}
For every integer $m\geq2$,
\[
 \Leb^2(E_m)>0\qquad\text{and}\qquad\intr E_m=\varnothing.
\]
For almost every $y\in[0,1]$, the section $E_m(y)$ contains a
non-degenerate interval and $E_m(y)=\overline{\intr E_m(y)}$.
The heights $y$ for which $\Leb^1(E_m(y))=0$ are dense in $[0,1]$.
\end{theorem}

\ifdefined\pdfxform
\begin{figure}[ht]
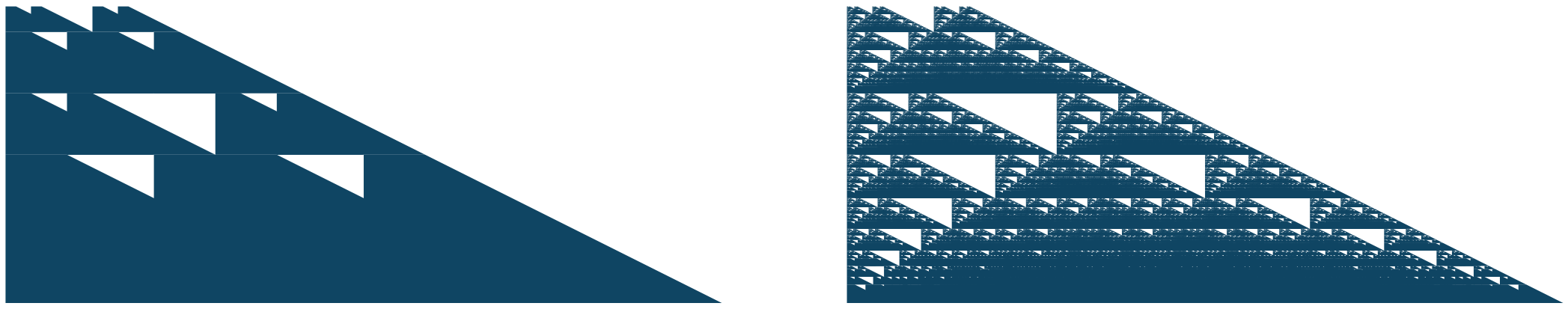

\centering
\resizebox{.96\linewidth}{!}{\makebox[525bp]{\showsets}}
\caption{The second and eighth approximations to $E_2$, starting
with the trapezoid $0\leq y\leq1$, $0\leq x\leq1+\sqrt2-2y$.}
\label{fig:plane}
\end{figure}
\fi

Figure~\ref{fig:plane} shows two approximations to $E_2$. None of the
sets $E_m$ gives an example on the line by orthogonal projection.
Indeed, the maps with $j=0$ generate $\{0\}\times[0,1]$, while
$F_{0,0}$ and $F_{0,1}$ generate $[0,a/b]\times\{0\}$, since $a>1/2$.
Every projection onto a line therefore contains a non-degenerate
interval.

The proofs of the two theorems are independent. In
Section~\ref{sec:line} the order in which we use the two bases is
described by a lattice path. The main point is to change its course
near forbidden sites without changing its limiting direction.
In Section~\ref{sec:plane} we use the identity $2a^m=1$ to show
that, for almost every $y$, finitely many translates of $E_m(y)$
cover all the dyadic rationals in $[0,1]$.

\section{A self-similar set on the real line}\label{sec:line}

We first explain the choice of the bases. Two powers $p^r,p^s$ of
the same integer $p\geq2$, where $1\leq r\leq s$ and $p^r\geq3$, give an
attractor of length zero. Indeed, in base $p$ each allowed digit
is a block of length $r$ or $s$ containing a nonzero digit. Any
$2s$ consecutive places contain a complete block. Grouping the first
$2sn$ places into blocks of length $2s$ gives a cover of total length
at most $(1-p^{-2s})^n$. For $M=4^s$ and $N=3^s$ as in
Theorem~\ref{thm:line}, coprimality will be used to prove positive
length, while the congruence $N\equiv3\pmod8$ will give empty interior.

Write $\{y\}$ for the fractional part of $y$. Reading a digit in
base $D$ replaces $y$ by $\{Dy\}$. Since the two operations commute,
the remainder after $i$ uses of $M$ and $j$ uses of $N$ is
\[
 x_{i,j}=\{M^iN^jx\},\qquad (i,j)\in\N_0^2.
\]
A choice of bases thus gives a path from the origin, with a right
step for $M$ and an upward step for $N$. Along a coding of $x\in K_s$
every remainder belongs to $K_s\subset(0,1)$, since
$Df_{D,d}(y)=d+y$ for $y\in K_s$.

Suppose that $x=k/M^h\in K_s$ with $k$ odd and $h\geq1$. Column $h$
consists of zeros. Hence a coding must eventually go straight up
some column $i<h$, in which
\[
 x_{i,j}=\{kN^j/2^q\},\qquad q=2s(h-i).
\]
An upward step requires $x_{i,j}\in J:=(1/N,1-1/N)$. We claim that
for every odd $k$ and every $q\geq3$ there is a $j\geq0$ such that
\begin{equation}\label{hit}
 kN^j\equiv\pm1\pmod{2^q}.
\end{equation}
For $q=3$ take $j=0$ or $1$, since $N\equiv3\pmod8$. Successive
squaring, starting with $N^2\equiv9\pmod{16}$, gives
\[
 N^{2^{q-2}}\equiv1+2^q\pmod{2^{q+1}}.
\]
As $kN^j$ is odd, replacing $j$ by $j+2^{q-2}$ adds $2^q$ to
$kN^j$ modulo $2^{q+1}$. Thus one of the two exponents lifts
\eqref{hit} to modulus $2^{q+1}$, proving the claim.
Applying it to $kN^{j_0}$ for arbitrary $j_0$ gives arbitrarily late
remainders equal to $2^{-q}$ or $1-2^{-q}$. Since $2^{-q}\leq1/M<1/N$,
the path cannot continue upwards. This proves the exclusion in
Theorem~\ref{thm:line} and hence the assertion about the interior,
as the excluded rationals are dense.

We turn to the length of $K_s$. Choose $x$ uniformly in $[0,1)$
and call $(i,j)$ bad if $x_{i,j}\notin J$. At all other sites both
steps are allowed, since $1<Dy<D-1$ for $y\in J$ and $D=M,N$.
An infinite path avoiding the bad sites therefore gives an expansion
of $x$ as in~\eqref{expansion}. Indeed, the error after $n$ digits
is the current remainder divided by $D_1\cdots D_n$.

Each site is bad with probability $2/N$, but all the sites depend
on the same $x$. To go round a cluster of bad sites we need room
before encountering the next one. We shall estimate the probability
of seeing two separated clusters in a given square and iterate the
estimate on larger scales. A related construction for dependent
oriented percolation appears in Baldasso and
Teixeira~\cite[Section~2]{BT}.

For $u\in\N_0^2$ and $\ell\in\N$, let
\[
 Q(u,\ell)=\{w\in\N_0^2:\disti{w-u}\leq3\ell\}.
\]
The following estimate rests on a simple observation. We can fix
all the entries in one square and still sample the lower left entry
of the other on a fine, equally spaced grid. The separation of the
squares governs the mesh of this grid, whereas their size bounds
the number of intervals we need to test.

\begin{lemma}\label{mix}
Suppose that $\disti{u-v}>100\ell$. If the events $A$ and $B$ are
determined by the bad sites in $Q(u,\ell)$ and $Q(v,\ell)$,
respectively, then
\[
 \PP(A\cap B)\leq \PP(A)\PP(B)+N^{-70\ell}\max\{\PP(A),\PP(B)\}.
\]
\end{lemma}

\begin{proof}
Suppose first that $v_1-u_1>100\ell$. Write
\[
 p=\max\{0,u_1-3\ell\},\qquad q=\max\{0,u_2-3\ell\},
 \qquad c=v_1-3\ell.
\]
Then $(p,q)$ is the lower left corner of $Q(u,\ell)$ and $c-p>97\ell$.
Write $x=(k+z)/M^c$, where $k$ and $z$ are independent and uniform
on $\{0,\ldots,M^c-1\}$ and $[0,1)$, respectively. For $(i,j)\in
Q(v,\ell)$ we have $i\geq c$ and $x_{i,j}=\{M^{i-c}N^jz\}$, so
$z$ determines $B$. On the other hand, putting $g=M^{c-p}$, we have
\[
 y:=x_{p,q}=\left\{\frac{N^q(k+z)}{g}\right\}.
\]
For each fixed $z$ this is uniform on the $g$ points
$(r+\{N^qz\})/g$, $0\leq r<g$. Indeed, multiplication by $N^q$
permutes the residues modulo $g$, each of which occurs $M^p$ times.

The event $A$ is of the form $y\in U$. To bound the number of
components of $U$, observe that every test in $Q(u,\ell)$ has the
form $\{M^iN^jy\}\in J$ with $0\leq i,j\leq6\ell$. For $d=M^iN^j$
the inverse image of $J$ consists of $d$ intervals. Between
consecutive endpoints of all these intervals the answer to every
test is constant. Counting the endpoints separately, $U$ is a
disjoint union of at most
\[
 2+4\sum_{i,j=0}^{6\ell}M^iN^j\leq20(MN)^{6\ell}
\]
intervals or singletons. Their total length is $\PP(A)$, since
$y$ is uniform on $[0,1)$ before $z$ is fixed.

An interval of length $r$ contains at most $gr+1$ grid points.
Thus, for each $z$, the proportion of choices of $k$ giving $A$
is at most $\PP(A)+20(MN)^{6\ell}/g$. Integrating over the values
of $z$ giving $B$, we obtain
\[
 \PP(A\cap B)\leq\left(\PP(A)+\frac{20(MN)^{6\ell}}{g}\right)\PP(B).
\]
If $v_2-u_2>100\ell$, interchange the coordinates and the roles of
$M$ and $N$. In either case $g\geq N^{97\ell}$, and $N<M<N^2$ gives
$20(MN)^{6\ell}/g\leq20N^{-79\ell}\leq N^{-70\ell}$. Interchanging
the two squares if necessary gives the stated maximum.
\end{proof}

Let $L_0=1$ and let
\[
 A_n=2^{20+n},\qquad L_{n+1}=A_nL_n\quad(n\geq0).
\]
Starting with the set $\B_0$ of bad sites, define
$\B_{n+1}\subset L_{n+1}\N_0^2$ by marking a grid point $p$ at
level $n+1$ if and only if there are $u,v\in\B_n$ with
\begin{equation}\label{two}
 \max\{\disti{u-p},\disti{v-p}\}\leq2L_{n+1},
 \qquad \disti{u-v}>100L_n.
\end{equation}
If $p$ is unmarked, the level $n$ marks within $2L_{n+1}$ of $p$
have diameter at most $100L_n$. If $p$ is marked, the separation of
the pair in~\eqref{two} allows us to apply Lemma~\ref{mix}.
For $u=(i,j)$ write $t_u=i+j$ for the time at which a path can
visit $u$.

\begin{lemma}\label{prob}
Let $G$ be the set of $x\in[0,1)$ for which, at every level $n\geq0$,
\begin{equation}\label{origin}
 t_u>L_{n+1}\qquad\text{for every }u\in\B_n.
\end{equation}
Then $\Leb^1(G)>1-2^{44}/N$.
\end{lemma}

\begin{proof}
For $u\in L_n\N_0^2$ the event $u\in\B_n$ is determined by the
bad sites in $Q(u,L_n)$. This follows by induction from~\eqref{two}
and $2L_{n+1}+3L_n\leq3L_{n+1}$. In particular $G$ is measurable.
We claim that
\[
 \PP(u\in\B_n)\leq b_n:=\frac2N\,2^{-10n}.
\]
There is equality at level zero. Assuming the bound at level $n$,
we have, for any pair satisfying the distance conditions
in~\eqref{two},
\[
 \PP(u,v\in\B_n)\leq b_n^2+N^{-70L_n}b_n\leq2b_n^2
\]
by Lemma~\ref{mix}, since $L_n\geq n+1$ gives $N^{-70L_n}\leq b_n$.
For fixed $p$ there are at most $4A_n+1$ choices per coordinate,
hence at most $(4A_n+1)^4\leq625A_n^4$ ordered pairs. Thus
\[
 \PP(p\in\B_{n+1})\leq1250 A_n^4b_n^2\leq b_{n+1},
\]
where the last inequality follows from
$1250 A_n^4b_n=2500\cdot2^{80-6n}/N<2^{-10}$, as $N\geq3^{65}>2^{102}$.
Finally, at most $(A_n+1)^2$ points of the level $n$ grid satisfy
$t_u\leq L_{n+1}$. Hence
\[
 \PP(G^c)\leq\sum_{n\geq0}(A_n+1)^2b_n
 \leq\frac{2^{43}}N\sum_{n\geq0}2^{-8n}<\frac{2^{44}}N .\qedhere
\]
\end{proof}

Fix $x\in G$. In the coordinates $t=i+j$, $z=i-j$, a limiting
frequency $\alpha$ of right steps corresponds to $z/t\to2\alpha-1$.
We start with the line $z=(2\alpha-1)t$ and modify it near the marks,
from coarse to fine scales. We can round the graph to a lattice path
at the end. Indeed, if $g(0)=0$ and $\Lip(g)\leq1/2$, then
\[
 i_t=\left\lfloor\frac{t+g(t)}2\right\rfloor,\qquad j_t=t-i_t
 \qquad(t\in\N_0)
\]
defines a path, since the increment of the expression inside the
floor lies in $[1/4,3/4]$. Moreover $|i_t-j_t-g(t)|<2$.

For $u=(i,j)$ write $z_u=i-j$. We say that $g$ avoids $\B_n$ up
to time $T$ if
\[
 |z_u-g(t_u)|>10L_n\qquad(u\in\B_n,\ t_u\leq T).
\]
A graph avoiding $\B_{n+1}$ can only meet isolated clusters of
level $n$ marks. A rise of order $L_n$ suffices to clear a whole
cluster. Spread over a time of order $L_{n+1}$, it changes the slope
by $O(1/A_n)$, a summable quantity.

\begin{lemma}\label{bend}
Fix $x\in G$, $n\geq0$ and $0<T<\infty$. Suppose that $g:\R\to\R$ satisfies
$g(0)=0$, $\Lip(g)\leq1/2$ and avoids $\B_{n+1}$ up to time $T$.
There is a function $h:\R\to[0,1000L_n]$ with $h(0)=0$ and $\Lip(h)\leq4000/A_n$
such that $g+h$ avoids $\B_n$ up to time~$T$.
\end{lemma}

\begin{proof}
Let $\ell=L_n$, $L=L_{n+1}$ and $e(u)=z_u-g(t_u)$. Let
\[
 C=\{v\in\B_n:t_v\leq T,\ |e(v)|\leq10\ell\}.
\]
For $v\in C$ we first prove the separation property
\begin{equation}\label{cluster}
 u\in\B_n,\quad \disti{u-v}<L
 \quad\Longrightarrow\quad \disti{u-v}\leq100\ell .
\end{equation}
Round both coordinates of $v$ down to multiples of $L$ to obtain
$p$. Then $t_p\leq t_v\leq T$, $t_v-t_p<2L$ and $|z_v-z_p|<L$.
It follows that
\[
 |e(p)|\leq |e(v)|+|z_v-z_p|+\tfrac12|t_v-t_p|
 <10\ell+2L<10L.
\]
Since $g$ avoids $\B_{n+1}$, $p$ is unmarked at level $n+1$. Both
$u$ and $v$ in~\eqref{cluster} are within $2L$ of $p$, so~\eqref{two}
gives~\eqref{cluster}.

For such $u$ we have $|t_u-t_v|,|z_u-z_v|\leq200\ell$ and hence
\[
 |e(u)|\leq10\ell+200\ell+\tfrac12\cdot200\ell=310\ell.
\]
We therefore raise the graph by $1000\ell$ at $t_v$, spreading the
rise over a time $L/4$ on either side. More precisely, let
\[
 h_v(t)=1000\ell\max\{1-4|t-t_v|/L,0\},\qquad
 h(t)=\max_{v\in C} h_v(t),
\]
with $h=0$ if $C$ is empty. The set $C$ is finite. Taking the maximum preserves the common Lipschitz bound
$4000\ell/L=4000/A_n$ even where several triangles overlap
(Figure~\ref{fig:triangles}).
Also $h(0)=0$, since $t_v>L$ by~\eqref{origin}.

\begin{figure}[ht]
\centering
\begin{tikzpicture}[x=1cm,y=1cm,>=stealth,font=\small]
 \begin{scope}
  \fill[inkblue!8] (0,0) rectangle (3.36,3.36);
  \draw[inkblue,dashed,thick] (0,0) rectangle (3.36,3.36);
  \draw[black!48,thin] (.67,.58) rectangle (2.35,2.26);
  \draw[inkblue,thick,fill=white] (1.21,1.21) rectangle (2.15,2.15);
  \foreach \x/\y in {1.68/1.68,1.4/1.43,1.93/1.32,1.37/1.71,1.99/2.015,2.02/1.75}
    \fill[markred] (\x,\y) circle[radius=1.55pt];
  \draw[fill=white,thick] (.67,.58) circle[radius=2.0pt];
  \node[below left=0pt] at (.67,.58) {$p$};
  \node[above=0pt] at (1.68,1.68) {$v$};
  \draw[<->] (1.68,2.73)--(3.36,2.73) node[midway,above] {$L$};
  \draw[black!60,densely dotted] (1.68,2.15)--(1.68,2.81);
  \draw[->] (3.57,1.68)--(2.15,1.68);
  \node[anchor=west,align=center] at (3.57,1.68) {radius\\$100\ell$};
 \end{scope}
 \begin{scope}[shift={(6.5,.56)},x=.815cm,y=1.08cm]
  \fill[inkblue!8] (1,0)--(3,1.75)--(4,.875)--(5,1.75)--(7,0)--cycle;
  \draw[->] (0,0)--(7.96,0) node[right] {$t$};
  \draw[->] (0,0)--(0,2.18) node[above] {$h$};
  \draw[gray,dashed] (0,1.75) node[left,black] {$1000\ell$} -- (5,1.75);
  \draw[gray,dashed] (3,0)--(3,1.75)--(5,0) (3,0)--(5,1.75)--(5,0);
  \draw[inkblue,very thick,line join=round] (.08,0)--(1,0)--(3,1.75)--(4,.875)--(5,1.75)--(7,0)--(7.74,0);
  \foreach \x/\s in {1/{t_v-L/4},3/{t_v},5/{t_w},7/{t_w+L/4}}
    \draw (\x,.06)--(\x,-.06) node[below,font=\footnotesize] {$\s$};
 \end{scope}
\end{tikzpicture}
\caption{The shaded region contains no level $n$ marks.
The thin square is the grid cell with corner $p$. The inner
square and the gap between the peaks of $h$ are enlarged.}
\label{fig:triangles}
\end{figure}
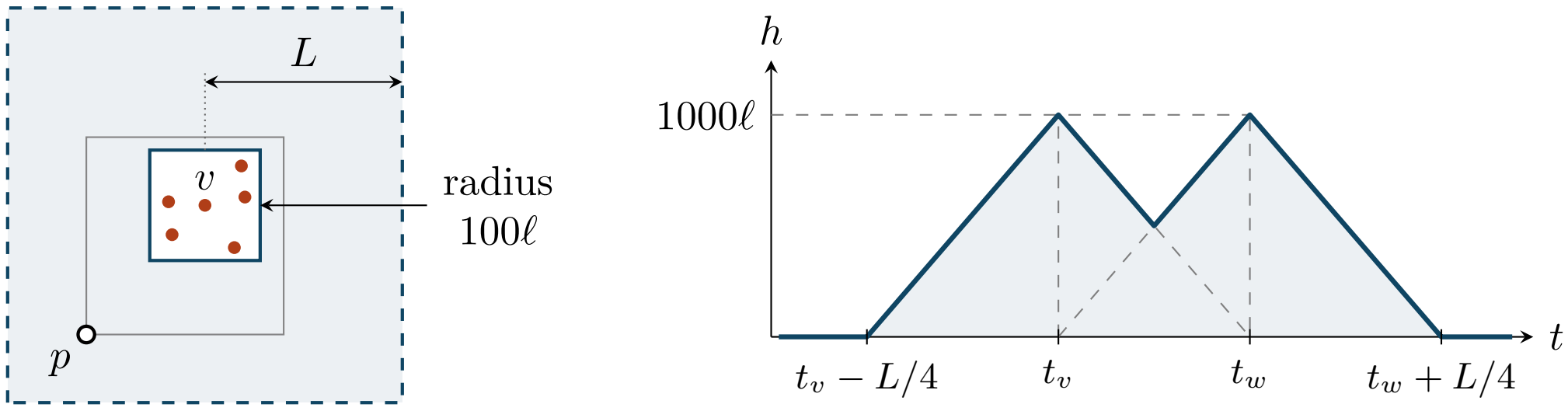

It remains to check that the detour does not bring the graph close
to another cluster. Suppose that $u\in\B_n$, $t_u\leq T$ and
$|e(u)-h(t_u)|\leq10\ell$. If $h(t_u)=0$, then $u\in C$ and
$h_u(t_u)=1000\ell$, a contradiction. Choose $v\in C$ with
$h(t_u)=h_v(t_u)>0$. Then $|t_u-t_v|<L/4$ and $|e(u)|\leq1010\ell$.
In the original coordinates,
\[
 \begin{aligned}
 2\disti{u-v}
 &=|t_u-t_v|+|z_u-z_v|\\
 &\leq\tfrac32|t_u-t_v|+|e(u)|+|e(v)|\\
 &<3L/8+1020\ell<2L,
 \end{aligned}
\]
since $L/\ell=A_n\geq2^{20}$. Thus~\eqref{cluster} applies. In
particular $|e(u)|\leq310\ell$ and $|t_u-t_v|\leq200\ell$, whence
\[
 h(t_u)\geq1000\ell(1-800\ell/L)>999\ell.
\]
This contradicts $|e(u)-h(t_u)|\leq10\ell$.
\end{proof}

\begin{proof}[Proof of Theorem~\ref{thm:line}]
It remains to find, for each $x\in G$ and $\alpha\in[1/3,2/3]$, a
path avoiding $\B_0$ with limiting frequency $\alpha$ of right steps.
Fix $m\geq1$ and take $T=L_m$. By~\eqref{origin} there are no
level $m$ marks up to time $T$. Starting with $g(t)=(2\alpha-1)t$,
apply Lemma~\ref{bend} successively for $n=m-1,\ldots,0$. At each
stage the graph passes through the origin and its Lipschitz constant
is bounded by
\[
 |2\alpha-1|+\sum_{n\geq0}\frac{4000}{A_n}
 \leq\frac13+\frac{8000}{2^{20}}<\frac12.
\]
The final graph avoids $\B_0$ by a margin of $10$, so rounding gives
a path of length $L_m$ missing all bad sites.

\filbreak
To pass to an infinite path we need a bound independent of $m$.
The level $n$ correction has height at most $1000L_n$ and, since it
vanishes at the origin, its value at time $t$ is at most $4000t/A_n$.
Adding the rounding error gives, for $t\leq L_m$,
\[
 2|i_t-\alpha t|\leq 2+\sum_{n\geq0}
 \min\left\{1000L_n,\frac{4000t}{A_n}\right\}.
\]
A diagonal subsequence of the finite paths stabilises
on every finite initial segment, giving an infinite path which misses
all bad sites and satisfies the same estimate. Dividing by $t$, each
summand tends to zero and is bounded by $4000/A_n$. Since the latter
bounds are summable, $i_t/t\to\alpha$. The result now follows from
Lemma~\ref{prob}.
\end{proof}

\section{Four similarities in the plane}\label{sec:plane}

Recall that $a=2^{-1/m}$, $m\geq2$, and $b=1-a<1/2$. The vertical
maps $g_0(y)=ay$ and $g_1(y)=a+by$ divide $[0,1]$ into $[0,a]$
and $[a,1]$. Except at the countably many endpoints of the intervals
$g_{\om_1}\circ\cdots\circ g_{\om_n}([0,1])$, each height $y$ has
a unique coding $\om\in\{0,1\}^{\N}$. This determines the contraction
ratio at each step in~\eqref{four}, leaving two horizontal choices.

Let $r_0=a$, $r_1=b$, $P_0=1$ and
\[
 P_n=P_n(\om)=\prod_{j=1}^n r_{\om_j},\qquad
 X_\om=\left\{\sum_{n=1}^{\infty}d_nP_n\ \bigg|\ d_n\in\{0,1\}\right\}.
\]
For a uniquely coded height $y$ we have $E_m(y)=X_\om$. Indeed,
the first $n$ horizontal maps compose to give
$x\mapsto\sum_{j=1}^n d_jP_j+P_nx$. Since $P_n\leq a^n$, the series
converges uniformly in the digits and $X_\om$ is compact.

Consider a coding $\om$ which, after $k$ symbols, alternates between
$0$ and $1$. Each further pair of symbols gives four horizontal
choices of ratio $ab$. Since $X_{\om'}\subset[0,a/b]$ for every
tail $\om'$ of $\om$, the level $k+2r$ intervals covering $X_\om$
have total length at most
\[
 \frac ab\,2^kP_k(4ab)^r\longrightarrow0,
 \qquad 4ab=1-(a-b)^2<1.
\]
Every tail of this coding contains both symbols and so
represents a height strictly between $0$ and $1$. The original height
therefore lies in the interior of each of its defining intervals
and has a unique coding. Appending $0101\ldots$ to each finite word
now gives a dense set of heights with sections of length zero,
since the level $n$ intervals have length at most $a^n$. This rules out an open rectangle in $E_m$, so
$\intr E_m=\varnothing$.

We next show that almost every section contains an interval.
For $\om=000\ldots$ this follows at once from $a^m=1/2$, since
the digits at the places $m,2m,\ldots$ give all binary expansions
in $[0,1]$. For general $\om$ a factor $a$ may be replaced by
$1-a$ at any step. We keep track of these replacements by treating
$a$ as an indeterminate. This will allow us to represent every
dyadic rational in $[0,1]$ by the allowed digits up to a remainder
in a fixed finite set, provided $\om$ satisfies a summability condition.

\filbreak
Write $k_n=\om_1+\cdots+\om_n$ and let
\[
 R_n(X)=X^{n-k_n}(1-X)^{k_n}.
\]
Then $R_n(a)=P_n$ and the leading coefficient of $R_n$ is
$(-1)^{k_n}$. If a polynomial in $\Z[X]$ has degree $n\geq m$, we
can therefore make its leading coefficient even by subtracting
either $0$ or $R_n$. At $X=a$ this records one digit and allows
us to lower the degree by using $2a^n=a^{n-m}$.

To control the coefficients in spite of cancellation at $a$, we use
$W(Q)=\sum_j |c_j|a^j$ for $Q(X)=\sum_j c_jX^j$. In particular,
\begin{equation}\label{majorant}
 W(R_n)=a^{n-k_n}(1+a)^{k_n}=:V_n.
\end{equation}
For related constructions using digit expansions we refer to
Bandt~\cite{Bandt}.

\begin{lemma}\label{lift}
If $\sum_{n=1}^\infty V_n<\infty$, then $X_\om$ contains a
non-degenerate interval.
\end{lemma}

\begin{proof}
Let $r\geq1$ and $0\leq k\leq2^r$ be integers. Start with
$Q_{mr}(X)=kX^{mr}$, so that $Q_{mr}(a)=W(Q_{mr})=k/2^r$.
For $n=mr,mr-1,\ldots,m$ denote the coefficient of $X^n$ in
$Q_n$ by $c$. Choose $d_n\in\{0,1\}$ so that
$c-d_n(-1)^{k_n}=2u$ for some $u\in\Z$, and let
\[
 Q_{n-1}(X)=Q_n(X)-d_nR_n(X)-2uX^n+uX^{n-m}.
\]
Then $Q_{n-1}$ has integer coefficients and degree at most $n-1$.
Moreover,
\[
 Q_n(a)=d_nP_n+Q_{n-1}(a),\qquad
 W(Q_{n-1})\leq W(Q_n)+V_n.
\]
Indeed, subtracting $d_nR_n$ increases the weight by at most $V_n$,
and replacing $2uX^n$ by $uX^{n-m}$ cannot increase it, since
$2|u|a^n=|u|a^{n-m}$. Iterating gives
\[
 \frac{k}{2^r}=\sum_{n=m}^{mr}d_nP_n+Q_{m-1}(a),
 \qquad W(Q_{m-1})\leq 1+\sum_{n\geq1}V_n=:B.
\]
The sum of the digit terms belongs to $X_\om$. The coefficient
of $X^i$ in $Q_{m-1}$ is an integer of absolute value at most
$Ba^{-i}$ for $0\leq i<m$. Thus only finitely many remainders
$Q_{m-1}(a)$ occur, independently of $k$ and $r$.

It follows that finitely many translates of $X_\om$ cover all the
dyadic rationals in $[0,1]$ and hence, by closedness, the whole
interval. If $X_\om$ had empty interior, we could successively
choose a nonempty open subinterval of $(0,1)$ missing the first
translate, a subinterval of this one missing the second, and so on.
This contradicts the covering.
\end{proof}

\begin{proof}[Proof of Theorem~\ref{thm:plane}]
Choose $y$ uniformly in $[0,1]$. The interval corresponding to a
word $\om_1\cdots\om_n$ has length $P_n$, so the symbols are
independent with probabilities $a$ and $b$ for $0$ and $1$,
respectively. By~\eqref{majorant}, $V_n$ is a product of $n$
independent copies of a random variable $Z$ taking the values
$a$ and $1+a$ with probabilities $a$ and $b$.

The first moment gives no decay, since $\E Z=a^2+b(1+a)=1$.
Taking square roots preserves the product structure, and strict
concavity gives
\[
 \rho:=\E\sqrt Z=a\sqrt a+b\sqrt{1+a}<\sqrt{\E Z}=1.
\]
Thus $\E\sqrt{V_n}=\rho^n$ and
\[
 \PP\{V_n\geq\rho^n\}\leq\rho^{-n/2}\E\sqrt{V_n}=\rho^{n/2}.
\]
Since these probabilities are summable, $V_n<\rho^n$ for all
sufficiently large $n$ at almost every height. Thus $\sum_n V_n$
converges and Lemma~\ref{lift} gives an interval in the section.

\filbreak
Fix such a coding $\om$ and write $\sigma^n\om$ for the sequence
obtained by deleting its first $n$ symbols. Since
$V_j(\sigma^n\om)=V_{n+j}(\om)/V_n(\om)$, the lemma applies to
every tail. For $x=\sum_{j\geq1}d_jP_j\in X_\om$ the set
\[
 \sum_{j=1}^n d_jP_j+P_nX_{\sigma^n\om}\subset X_\om
\]
contains both $x$ and a non-degenerate interval. Its diameter is
at most $a^{n+1}/b$, so $X_\om=\overline{\intr X_\om}$.

Finally, since $E_m$ is compact, for each pair of rationals $p<q$
the set $Y_{p,q}=\{y\in[0,1]:[p,q]\subset E_m(y)\}$ is closed.
The countable union of these sets has length one. For some pair
$p<q$ we therefore have
\[
 \Leb^2(E_m)\geq\Leb^2\big([p,q]\times Y_{p,q}\big)
 =(q-p)\Leb^1(Y_{p,q})>0.\qedhere
\]
\end{proof}

\end{document}